\documentclass[11pt]{amsart}
\usepackage[T1]{fontenc}
\usepackage{amsmath,amssymb,amsthm,mathtools,microtype}
\usepackage[margin=1in]{geometry}
\usepackage{xcolor}
\definecolor{linkred}{HTML}{FF0000}
\definecolor{citeblue}{HTML}{0000FF}
\usepackage[colorlinks=true,linktoc=page,linkcolor=linkred,citecolor=citeblue,urlcolor=citeblue]{hyperref}

\usepackage{mdframed}
\newmdenv[backgroundcolor=black!5,linecolor=black!65,linewidth=0.4pt,
  roundcorner=3pt,skipabove=8pt,skipbelow=8pt,innerleftmargin=6pt,
  innerrightmargin=6pt]{mainresult}
\pdftrailerid{}
\hypersetup{pdftitle={Points around which planar Brownian motion winds n times: almost sure asymptotics at a single level}}

\newtheorem{theorem}{Theorem}[section]
\newtheorem{proposition}[theorem]{Proposition}
\newtheorem{lemma}[theorem]{Lemma}
\newtheorem{corollary}[theorem]{Corollary}
\theoremstyle{remark}
\newtheorem{remark}[theorem]{Remark}
\numberwithin{equation}{section}

\newcommand{\PP}{\mathbb P}
\newcommand{\EE}{\mathbb E}
\newcommand{\Leb}{\operatorname{Leb}}
\newcommand{\cA}{\mathcal A}
\newcommand{\cT}{\mathcal T}

\title[Single-level Brownian winding areas]{Points around which planar Brownian motion winds $n$ times: almost sure asymptotics at a single level}
\author[Q. Wang et al.]{Qihang Wang\textsuperscript{1,\dag}}
\author[]{Zhiyi Li\textsuperscript{2,3,\dag}}
\author[]{Bolin Qiu\textsuperscript{4}}
\author[]{Qifeng Guo\textsuperscript{4}}
\author[]{Shuaijia Wang\textsuperscript{4}}
\author[]{Yuan Zhong\textsuperscript{5}}
\author[]{Renqiu Xia\textsuperscript{4,*}}
\thanks{\textsuperscript{\dag}Qihang Wang and Zhiyi Li contributed equally to this work.}
\thanks{\textsuperscript{*}Corresponding author: Renqiu Xia (\href{mailto:xiarenqiu@sjtu.edu.cn}{xiarenqiu@sjtu.edu.cn}).}
\thanks{\textsuperscript{1}School of Mathematical Sciences, Peking University, Beijing 100871, China.}
\thanks{\textsuperscript{2}Department of Modern Physics, University of Science and Technology of China, Hefei, Anhui 230026, China.}
\thanks{\textsuperscript{3}CAS Key Laboratory of Theoretical Physics, Institute of Theoretical Physics, Chinese Academy of Sciences, Beijing 100190, China.}
\thanks{\textsuperscript{4}School of Artificial Intelligence, Shanghai Jiao Tong University, Shanghai, China.}
\thanks{\textsuperscript{5}Wuhu Qiheng Co., Ltd., Wuhu, China.}
\hypersetup{pdfauthor={Qihang Wang, Zhiyi Li, Bolin Qiu, Qifeng Guo, Shuaijia Wang, Yuan Zhong, Renqiu Xia}}
\date{}

\begin{document}
\begin{abstract}
Let \(A_n\) be the area of the set of points around which a planar Brownian path of unit duration makes at least \(n\) but fewer than \(n+1\) turns. In 1994 Werner proved that \(2\pi n^2 A_n\) converges to \(1\) in \(L^2\), and noted that his method does not give almost sure convergence. We prove that the convergence holds almost surely and in every finite \(L^p\), with error \(O((\log n)^{13}/n)\) as \(n\to\infty\). The same estimate holds for the Brownian loop, which yields the second-moment asymptotic \(\EE[A_n^2]\sim(2\pi n^2)^{-2}\) anticipated by Werner. In fact a single high sector records where the path spends its time: after multiplication by \(2\pi n^2\), area measure on the \(n\)-th sector converges weakly, almost surely, to the occupation measure of the path. The proof rests on an exact property of one Brownian bridge. Close the bridge by the segment joining its endpoints. For each point off that segment, the probability of winding \(k\) times around it has leading term \(1/(2\pi k^2)\) times the expected occupation density of the bridge at that point.
\end{abstract}
\maketitle
\clearpage
\setcounter{tocdepth}{1}
\tableofcontents
\clearpage

\section{Introduction}\label{sec:intro}

\subsection{Points with large winding}
Let \(W\) be a planar Brownian motion started at the origin. For a point \(y\) off its trace, the continuous determination of \(\arg(W_s-y)\) records how the path turns around \(y\). The classical questions fix the point \(y\) and ask for the law of this angle. Spitzer showed that the winding around a fixed point up to time \(t\), divided by \(\frac12\log t\), converges in law to a Cauchy distribution as \(t\to\infty\) \cite{spitzer}, and Pitman and Yor \cite{pitmanyor} and Shi \cite{shi} developed this asymptotic theory much further. For the Brownian loop, Yor computed the exact law of the index around a fixed point \cite{yor}; see also Mansuy and Yor \cite{mansuyyor}. Winding laws of this kind had appeared earlier in Edwards' study of polymers with topological constraints \cite{edwards}, and Comtet, Desbois and Ouvry computed the joint law of the index and the algebraic area of a closed Brownian curve \cite{cdo}.

Werner turned the question around \cite{werner}: fix the path and let the observation point vary. Let \(A_n\) be the area of the set of points \(y\) whose total angular increment \(\theta^y\) over \([0,1]\) lies in \([2\pi n,2\pi(n+1))\). With the convention in Remark~\ref{rem:werner-convention}, Werner proved \cite[Th\'eor\`eme~1]{werner} that
\[
2\pi n^2A_n\longrightarrow1\qquad\text{in }L^2 .
\]
His proof computes the first two moments through a delicate analysis of the two-point function. The guiding heuristic is that, in order to wind \(n\gg1\) times around \(y\), the path must come very close to \(y\) exactly once and make almost all of its turns during that single visit. Werner also recorded three natural further questions.
\begin{enumerate}
\item[(i)] \emph{Almost sure convergence.} He remarked that his method does not give almost sure convergence, because the estimates are not precise enough \cite[\S4.9]{werner}.
\item[(ii)] \emph{Higher moments.} He indicated that the argument should extend, at the price of heavy notation, to convergence in \(L^p\) for \(p>2\) \cite[\S5.2]{werner}.
\item[(iii)] \emph{The Brownian loop.} For the loop he expected \(\EE[A_n^2]\sim(2\pi n^2)^{-2}\sim(\EE A_n)^2\) \cite[\S5.3]{werner}.
\end{enumerate}

The first moment of the loop is known exactly. Comtet, Desbois and Ouvry obtained the mean area \(\EE A_n=(2\pi n^2)^{-1}\), \(n\neq0\), by physical methods \cite{cdo}, and Garban and Trujillo Ferreras derived it rigorously by integrating Yor's law \cite[Theorem~5.1]{gt}. As they point out, this computation gives no information on second moments. Sauzedde studied the cumulative area \(D_N\) of the points around which the motion, closed by a straight segment, has index at least \(N\). He proved that \(2\pi ND_N-1=O(N^{-\delta})\) for every \(\delta<1/2\), in every \(L^p\) and almost surely, and left open whether the exponent \(1/2\) is optimal \cite[Theorem~1.5]{sauzedde}. He also proved that the corresponding cumulative measures converge almost surely to the occupation measure \cite{evenly}.

These cumulative results do not reach a single level. Both \(D_N\) and \(D_{N+1}\) are of order \(N^{-1}\), so their difference is of order \(N^{-2}\), while the available error \(N^{-1-\delta}\) is larger than this difference. A method that is precise at the scale of one level is needed.

\subsection{Results}
Let \(W\) be either a planar Brownian motion on \([0,1]\) started at \(0\) (the \emph{motion}), or a Brownian bridge on \([0,1]\) from \(0\) to \(0\) (the \emph{loop}). The trace of \(W\) and the segment joining \(W_1\) to \(W_0\) have zero area. For \(y\) outside both, let \(n_W(y)\in\mathbb Z\) be the index around \(y\) of the closed curve obtained by following \(W\) and returning along that segment. For the motion let \(\theta^y\) be the continuous angular increment of \(W-y\) over \([0,1]\). We consider the winding sectors
\[
S_n^{\theta}=\{y:2\pi n\le\theta^y<2\pi(n+1)\},\qquad
S_n=\{y:n_W(y)=n\}.
\]
For the loop \(\theta^y=2\pi n_W(y)\), so the two definitions agree. Write \(\cA_n\) for any one of the areas \(\Leb(S_n^\theta)\), \(\Leb(S_n)\) of the motion, or \(\Leb(S_n)\) of the loop, and put
\[
b_n=\frac{(\log n)^{13}}{n}\qquad(n\ge3).
\]
A random sequence is \(O_\omega(b_n)\) if, almost surely, its ratio to \(b_n\) is bounded.

\begin{mainresult}
\begin{theorem}\label{thm:main}
For every \(0<p<\infty\) there is a constant \(C_p\) such that, for all integers \(|n|\ge3\),
\begin{equation}\label{eq:main}
\bigl\|2\pi n^2\cA_n-1\bigr\|_p\le C_p\,b_{|n|}.
\end{equation}
Moreover, almost surely, \(2\pi n^2\cA_n-1=O_\omega(b_{|n|})\) as \(|n|\to\infty\).
\end{theorem}
\end{mainresult}

Theorem~\ref{thm:main} answers questions (i) and (ii), with an explicit rate. For \(p<1\) the \(L^p\) quantity is the usual quasi-norm. By Brownian scaling, the area \(A^t_n\) of a sector of the motion on \([0,t]\) satisfies \(2\pi n^2A_n^t\to t\) with the same rates, for each fixed \(t>0\). The almost sure statement holds for each fixed duration; it makes no assertion about a common event for all durations.

\begin{remark}[Werner's normalization]\label{rem:werner-convention}
Werner defines the angle with the initial determination \(\theta^y_0\in[0,2\pi)\) and uses the sector \(\{\theta^y_0+\theta^y\in[2\pi n,2\pi(n+1))\}\) \cite{werner}. On this sector the closed index \(n_W(y)\) takes the single value in \(\{n-1,n,n+1\}\) determined by \(y\) and \(W_1\). The proof below only uses that the target index is such a function of \(y\) and of the endpoints, within distance one of \(n\). This gives Theorems~\ref{thm:main} and~\ref{thm:space} for these sectors as well. The mean expansion in Proposition~\ref{prop:mean} uses the angular conventions stated there.
\end{remark}

For the loop, combining Theorem~\ref{thm:main} with the exact mean of \cite{gt} answers question (iii).

\begin{corollary}[Moments of loop sectors]\label{cor:loop}
For the loop and every \(p>0\), \(n^{2p}\EE[A_n^p]\to(2\pi)^{-p}\) as \(|n|\to\infty\). In particular
\begin{equation}\label{eq:loop2}
0\le n^4\EE[A_n^2]-\frac1{4\pi^2}=O\Bigl(\frac{(\log|n|)^{26}}{n^2}\Bigr).
\end{equation}
\end{corollary}

Is the rate \(1/n\) in Theorem~\ref{thm:main} the right one? For the motion, the answer depends on how the sector is defined, and it is already visible in the mean. For angular increments the mean has a correction of exact order \(1/|n|\), so the rate cannot be improved in \(L^p\), \(p\ge1\), except for the logarithmic factor.

\begin{proposition}[Means of motion sectors]\label{prop:mean}
For the motion and every integer \(|n|\ge3\),
\begin{equation}\label{eq:mean}
\EE\bigl[2\pi n^2\Leb(S_n^{\theta})\bigr]=1-\frac1n+O\Bigl(\frac1{n^2}\Bigr),\qquad
\EE\bigl[2\pi n^2\Leb(S_n)\bigr]=1+O\Bigl(\frac1{n^2}\Bigr).
\end{equation}
Consequently \(\|2\pi n^2\Leb(S_n^\theta)-1\|_p\ge|n|^{-1}-O(n^{-2})\) for every \(p\ge1\).
\end{proposition}

The term \(-1/n\) has a simple origin. Closing the path by its chord shifts the effective level from \(n\) to \(n+\psi\), where \(\psi\in[0,1)\) is the normalized angle of the chord seen from \(y\). Reflection across the chord shows that \(\psi\) has average \(1/2\) for the relevant weight, and \((n+\tfrac12)^{-2}=n^{-2}(1-1/n+O(n^{-2}))\). For the chord-closed sectors the corresponding shift is the signed normalized chord angle, which has average zero by the same reflection, and for the loop the exact mean of \cite{gt} carries no correction at all.

Summing the chord-closed sectors in Theorem~\ref{thm:main} gives a rate for the cumulative area, and the first-order bias of its mean shows that this rate is the best possible power in \(L^1\).

\begin{corollary}[Cumulative sectors]\label{cor:cumulative}
For the motion or the loop let \(D_N=\Leb\{y:n_W(y)\ge N\}\). For every \(0<p<\infty\) and \(N\ge3\),
\[
\bigl\|2\pi ND_N-1\bigr\|_p\le C_p\frac{(\log N)^{13}}N,\qquad
2\pi ND_N-1=O_\omega\Bigl(\frac{(\log N)^{13}}N\Bigr),
\]
and \(\EE[2\pi ND_N]=1+\frac1{2N}+O(N^{-2})\).
In particular the exponent \(\delta<1/2\) in \cite[Theorem~1.5]{sauzedde} improves to \(1\), up to the logarithm, and the mean correction rules out any larger exponent in \(L^p\) for \(p\ge1\).
\end{corollary}

Finally, the area of a high sector is not only of the right total size; it is spread along the path according to the time the path spends there. Write \(\nu_W(f)=\int_0^1f(W_s)\,ds\) for the occupation measure, and let \(S_n^\star\) denote any of the sectors above.

\begin{mainresult}
\begin{theorem}[A single sector sees the occupation measure]\label{thm:space}
Put \(\mu_n(dy)=2\pi n^2\mathbf 1_{S_n^\star}(y)\,dy\). Almost surely \(\mu_n\Rightarrow\nu_W\) weakly as \(|n|\to\infty\). For each bounded Lipschitz function \(f\), \(\mu_n(f)-\nu_W(f)=O_\omega(b_{|n|})\), and its \(L^p\) quasi-norm is \(O_{f,p}(b_{|n|})\) for every \(0<p<\infty\). For the motion on \([0,t]\) the same holds with the occupation measure up to time \(t\).
\end{theorem}
\end{mainresult}

For \(f=1\), Theorem~\ref{thm:space} is the area statement of Theorem~\ref{thm:main}. To our knowledge, neither an almost sure result nor an \(L^p\) result with \(p>2\) was previously available for a single winding level, and the same is true of the loop second moment in Corollary~\ref{cor:loop}.

\subsection{The idea: winding coefficients are occupation densities}
The proof combines one exact formula for a single bridge with a reduction of the whole path to many short bridges.

\emph{One bridge.} For a fixed bridge with endpoints \(x,z\) and duration \(h\), the probability that it winds \(k\) times around \(y\) is
\[
\PP(N_y=k)=\frac{c_{h,x,z}(y)}{k^2}\Bigl(1+O\bigl(|k|^{-1}\bigr)\Bigr),
\]
for fixed \(h,x,z,y\) with \(y\) off the segment from \(x\) to \(z\). Lemma~\ref{lem:onebridge} gives the uniform remainder in terms of \(|x-y||z-y|/h\). The key observation is that the coefficient is an occupation density:
\begin{equation}\label{eq:identity-intro}
c_{h,x,z}(y)=\frac1{2\pi}\int_0^h\frac{p_s(x,y)\,p_{h-s}(y,z)}{p_h(x,z)}\,ds,
\end{equation}
where \(p_s\) is the planar heat kernel (Proposition~\ref{prop:occupation}). The integrand is the density of the bridge at time \(s\), so the right side is the expected occupation density of the bridge at \(y\), divided by \(2\pi\). This is an exact identity for every bridge, not an asymptotic statement. It makes Werner's one-visit heuristic exact at the level of the leading coefficient: the chance of \(k\) turns around \(y\) is, to leading order, the expected occupation density at \(y\) divided by \(2\pi k^2\). By the Chapman--Kolmogorov equation, \(\int c_{h,x,z}=h/(2\pi)\) for all endpoints. Hence, if the path is cut into many short bridges, their integrated coefficients add up to exactly \(1/(2\pi)\), wherever the cut points lie.

\emph{Many bridges at one level.} The remaining difficulty is to work at a single level. Cut the path at \(T\asymp n^{10}\) equally spaced times. Given the vertices \(z_i=W_{i/T}\), the short bridges between them are independent. The index of the whole path around \(y\) is the index of the polygon through the vertices plus the sum of the indices \(N_i(y)\) of the short bridges, each closed by its chord. These summands are independent integer variables whose probabilities at \(k\) are asymptotic to \(c_i(y)/k^2\). For such heavy tails a large sum is typically produced by a single large summand, and this one-big-jump principle predicts
\[
\PP\Bigl(\sum_iN_i(y)=v\Bigr)\approx\frac{\sum_ic_i(y)}{v^2}.
\]
Lemma~\ref{lem:local} proves this at a single atom, with relative error \(O((1+\log|v|)/|v|)\) for fixed parameters and explicit dependence on the number of summands. Together with the occupation identity, it computes the conditional mean of the sector area given the vertices up to an error \(b_n\), uniformly over the vertex configurations that occur with high probability (Proposition~\ref{prop:condmean}).

\emph{Concentration.} Confining each short bridge to a small disk around its starting vertex makes the sector area a function of independent coordinates, each of which has a small influence. For the confined bridges, McDiarmid's inequality gives deviation probabilities \(\exp(-cn^4(\log n)^{24})\) at scale \(b_n\). Removing the confinement and discarding exceptional meshes costs a probability of arbitrarily high polynomial order. The resulting bounds are summable in \(n\), so the Borel--Cantelli lemma applies, and the moment bounds follow from the crude estimate \(\cA_n\le\pi\sup_s|W_s|^2\).

\subsection{Related work and organization}
The area of winding sectors is closely tied to stochastic Green formulas. Werner showed that suitable truncations of the winding integral \(\int n_W(y)\,dy\) converge to the L\'evy area \cite{wernergreen} and studied the explosion of the Amperean area \cite{amp}. Le Gall's Saint-Flour notes give background on planar Brownian motion, its winding and the Wiener sausage \cite{legall}. Sauzedde gave approximation-free definitions of the L\'evy area through winding \cite{sauzedde}, extended stochastic Green formulas to inhomogeneous magnetic fields \cite{sauzeddegreen}, studied joint winding of two independent motions \cite{sauzeddeinter}, and constructed the renormalized Amperean area \cite{renorm}. Winding fields of loop soups were studied by Le Jan \cite{lejan}. The local estimate of Section~\ref{sec:local} is a quantitative relative of the local subexponential theory \cite{afk,fkz}. The moment and martingale bounds of Section~\ref{sec:mesh} go back to Kac's moment formula \cite{fitzpitman} and to Freedman's inequality \cite{freedman}.

Section~\ref{sec:onebridge} derives the law of one bridge and its uniform expansion. Section~\ref{sec:occupation} proves the occupation identity and Proposition~\ref{prop:mean}. Section~\ref{sec:local} proves the local estimate for sums. Sections~\ref{sec:mesh}--\ref{sec:concentration} prove Theorem~\ref{thm:main} and Corollaries~\ref{cor:loop} and~\ref{cor:cumulative}. Section~\ref{sec:space} proves Theorem~\ref{thm:space}. Section~\ref{sec:questions} lists open questions.

Throughout, \(C\) denotes a constant whose value may change from line to line. It depends only on the indicated parameters, and never on \(n\), on the spatial point or on the bridge endpoints. We write \(\log_+x=\max(0,\log x)\) and \(p_s(a,b)=(2\pi s)^{-1}\exp(-|a-b|^2/(2s))\).

\section{The winding law of one bridge}\label{sec:onebridge}

We first compute the law of the winding of a single bridge around a point, and then expand it for large winding numbers, uniformly in the duration and in the endpoints.

Consider a planar Brownian bridge of duration \(h>0\) from \(x\) to \(z\). For \(y\) different from its endpoints and off their joining segment, let \(N_y\) be the index around \(y\) of the bridge closed by that segment. Write
\[
r=|x-y|,\quad r'=|z-y|,\quad u=\frac{rr'}h,\quad
\phi=\operatorname{Arg}\frac{z-y}{x-y}\in(-\pi,\pi).
\]
The closing segment turns by \(-\phi\) around \(y\), so the continuous angular increment of the bridge is \(\phi+2\pi N_y\). Define
\begin{equation}\label{eq:coef}
c_{h,x,z}(y)=\frac{e^{-u\cos\phi}K_0(u)}{2\pi^2},
\end{equation}
where \(K_0\) is the modified Bessel function of the second kind.

\begin{proposition}[Exact law]\label{prop:law}
For every integer \(k\neq0\), with \(\theta=2\pi k+\phi\),
\begin{equation}\label{eq:law}
\PP_h^{x,z}(N_y=k)=2e^{-u\cos\phi}\int_0^\infty e^{-u\cosh s}K_\theta(s)\,ds,
\end{equation}
where
\[
K_\theta(s)=\frac{\theta^2-\pi^2-s^2}{(s^2+(\theta+\pi)^2)(s^2+(\theta-\pi)^2)}.
\]
\end{proposition}

For the loop (\(x=z\)) this is Yor's formula \cite{yor}. We include the short derivation because the normalization at general endpoints is used below.

\begin{proof}
Write \(W_s-y=R_se^{i\Theta_s}\) with \(\Theta\) continuous. By the skew-product representation \cite[Ch.~V, \S2]{revuzyor}, \(\Theta_s-\Theta_0=\beta(H_s)\) with \(H_s=\int_0^sR_v^{-2}\,dv\), where \(\beta\) is a real Brownian motion independent of the radial process \(R\), a two-dimensional Bessel process. For \(\nu\ge0\) let \(P^{(\nu)}_r\) be the law of the Bessel process of index \(\nu\) started at \(r>0\). Its transition density is \(q^{(\nu)}_h(r,r')=(r'/h)(r'/r)^\nu e^{-(r^2+r'^2)/(2h)}I_\nu(rr'/h)\), and on the \(\sigma\)-field of time \(h\) \cite[Ch.~XI, \S1]{revuzyor}, \cite{yor},
\[
\frac{dP^{(\nu)}_r}{dP^{(0)}_r}=\Bigl(\frac{R_h}{r}\Bigr)^\nu\exp\Bigl(-\frac{\nu^2}2H_h\Bigr).
\]
Hence, for real \(\nu\),
\[
\EE_r\bigl[e^{i\nu(\Theta_h-\Theta_0)};R_h\in dr'\bigr]
=\EE^{(0)}_r\bigl[e^{-\nu^2H_h/2};R_h\in dr'\bigr]
=\frac{r'}he^{-(r^2+r'^2)/(2h)}I_{|\nu|}\Bigl(\frac{rr'}h\Bigr)dr'.
\]
The series \(I_\nu(u)=\sum_{j\ge0}(u/2)^{2j+\nu}/(j!\,\Gamma(j+\nu+1))\) gives \(I_\nu(u)\le(u/2)^\nu e^{u^2/4}/\Gamma(\nu+1)\), which is integrable in \(\nu\ge0\). Fourier inversion therefore gives the joint density of the endpoint and the lifted angle, with respect to planar area on the covering space of \(\mathbb R^2\setminus\{y\}\):
\begin{equation}\label{eq:kernel}
q_h(r,r';\theta)=\frac{e^{-(r^2+r'^2)/(2h)}}{\pi h}\int_0^\infty\cos(\nu\theta)I_\nu(u)\,d\nu .
\end{equation}
Divide by \(p_h(x,z)=(2\pi h)^{-1}e^{-(r^2+r'^2-2rr'\cos\phi)/(2h)}\) and evaluate at \(\theta=2\pi k+\phi\):
\[
\PP_h^{x,z}(N_y=k)=2e^{-u\cos\phi}\int_0^\infty\cos(\nu\theta)I_\nu(u)\,d\nu .
\]
Now use \cite[\S10.32, (10.32.4) and (10.32.9)]{dlmf}:
\begin{equation}\label{eq:schlafli}
\begin{split}
I_\nu(u)&=\frac1\pi\int_0^\pi e^{u\cos a}\cos(\nu a)\,da-\frac{\sin(\pi\nu)}\pi\int_0^\infty e^{-u\cosh s-\nu s}\,ds,\\
K_0(u)&=\int_0^\infty e^{-u\cosh s}\,ds .
\end{split}
\end{equation}
Insert a factor \(e^{-\epsilon\nu}\) before interchanging integrals. In the first term, the damped cosine transforms are Poisson kernels \(\frac12[\epsilon/(\epsilon^2+(\theta-a)^2)+\epsilon/(\epsilon^2+(\theta+a)^2)]\). Since \(|\theta|>\pi\ge a\), they tend to zero uniformly in \(a\). In the second term,
\[
\begin{split}
\int_0^\infty e^{-s\nu}\cos(\theta\nu)\sin(\pi\nu)\,d\nu
&=\frac12\Bigl(\frac{\pi+\theta}{s^2+(\pi+\theta)^2}+\frac{\pi-\theta}{s^2+(\pi-\theta)^2}\Bigr)\\
&=\frac{\pi(s^2+\pi^2-\theta^2)}{(s^2+(\theta+\pi)^2)(s^2+(\theta-\pi)^2)} .
\end{split}
\]
The denominators stay bounded away from zero as \(\epsilon\downarrow0\), so dominated convergence applies and gives \eqref{eq:law}.
\end{proof}

\begin{lemma}[Uniform expansion]\label{lem:onebridge}
There is a universal constant \(C\) such that for all \(h,x,z,y\) as above and all integers \(|k|\ge2\),
\begin{align}
\Bigl|\PP_h^{x,z}(N_y=k)-\frac{c_{h,x,z}(y)}{(k+\phi/2\pi)^2}\Bigr|
&\le\frac{C\,c_{h,x,z}(y)\bigl(1+\log_+^2(1/u)\bigr)}{k^4},\label{eq:exp-fine}\\
\Bigl|\PP_h^{x,z}(N_y=k)-\frac{c_{h,x,z}(y)}{k^2}\Bigr|
&\le\frac{C\,c_{h,x,z}(y)}{k^2}\Bigl(\frac1{|k|}+\frac{1+\log_+^2(1/u)}{k^2}\Bigr),\label{eq:exp}\\
\PP_h^{x,z}(N_y=k)&\le\frac{C\,c_{h,x,z}(y)}{k^2},\qquad
c_{h,x,z}(y)\le C\bigl(1+\log_+(1/u)\bigr).\label{eq:exp-bound}
\end{align}
\end{lemma}

The uniformity in \(h\) and in the endpoints matters, because later \(h\to0\) with \(n\) and the endpoints are random. The quantity \(u\) compares the distances from \(y\) to the endpoints with the diffusive scale \(\sqrt h\). If \(u<1\) then \(y\) lies within distance \(\sqrt h\) of an endpoint, so the logarithmic factors only matter near the endpoints.

\begin{proof}
Let \(|\theta|\ge3\pi\). For \(s\ge0\) both factors in the denominator of \(K_\theta\) lie between \(\frac49(s^2+\theta^2)\) and \(\frac{16}9(s^2+\theta^2)\). Over a common denominator, the numerator of \(K_\theta(s)-\theta^{-2}\) is \(\pi^2\theta^2-3s^2\theta^2-s^4-2\pi^2s^2-\pi^4\). Using \((s^2+\theta^2)^2\ge2s^2\theta^2\) for the \(s^4\) term, we get
\begin{equation}\label{eq:K-bounds}
|K_\theta(s)|\le C\theta^{-2},\qquad|K_\theta(s)-\theta^{-2}|\le C(1+s^2)\theta^{-4}.
\end{equation}
We also claim
\begin{equation}\label{eq:log-moment}
\int_0^\infty(1+s^2)e^{-u\cosh s}\,ds\le C\bigl(1+\log_+^2(1/u)\bigr)K_0(u).
\end{equation}
For \(u\le1/4\), split at \(L=\log(2/u)\). The part \(s\le L\) is at most \(L+L^3/3\). For \(s\ge L\), \(u\cosh s\ge e^{s-L}\), so that part is at most \(\int_0^\infty(1+(L+t)^2)e^{-e^t}\,dt=O(1+L^2)\). On the other hand \(u\cosh s\le1\) for \(s\le\log(1/u)\), so \(K_0(u)\ge e^{-1}\log(1/u)\). For \(u\ge1\), \(\cosh s\ge1+s^2/2\) bounds the left side by \(Ce^{-u}u^{-1/2}\), and integrating over \(s\le u^{-1/2}\) gives \(K_0(u)\ge e^{-u-1}u^{-1/2}\). The range \(1/4\le u\le1\) is compact, and both sides are continuous and positive there.

Now \(2e^{-u\cos\phi}K_0(u)\theta^{-2}=4\pi^2c_{h,x,z}(y)\theta^{-2}=c_{h,x,z}(y)(k+\phi/2\pi)^{-2}\). Since \(|\theta|\ge\frac32\pi|k|\) for \(|k|\ge2\), \eqref{eq:law}, \eqref{eq:K-bounds} and \eqref{eq:log-moment} give \eqref{eq:exp-fine} and the first bound in \eqref{eq:exp-bound}. Then \eqref{eq:exp} follows from \(|(k+\phi/2\pi)^{-2}-k^{-2}|\le C|k|^{-3}\). Finally \(e^{-u\cos\phi}K_0(u)\le e^uK_0(u)\), which is at most \(C(1+\log(1/u))\) for \(u\le1\) and at most \(Cu^{-1/2}\) for \(u\ge1\).
\end{proof}

\section{The coefficient is an occupation density}\label{sec:occupation}

The coefficient \(c_{h,x,z}(y)\) in \eqref{eq:coef} was defined through a Bessel function. We now show that it has a direct probabilistic meaning, which links the winding law of one bridge to the occupation measure of the whole path.

\begin{proposition}[Occupation identity]\label{prop:occupation}
For every \(h>0\) and all \(x,z,y\) as in Section~\ref{sec:onebridge},
\begin{equation}\label{eq:identity}
c_{h,x,z}(y)=\frac1{2\pi}\int_0^h\frac{p_s(x,y)\,p_{h-s}(y,z)}{p_h(x,z)}\,ds .
\end{equation}
Consequently
\begin{equation}\label{eq:mass}
\int_{\mathbb R^2}c_{h,x,z}(y)\,dy=\frac h{2\pi}.
\end{equation}
\end{proposition}

\begin{proof}
Substitute \(v=s/(h-s)\). Then \(h\,ds/(2\pi s(h-s))=dv/(2\pi v)\), and the exponent becomes \(-(r^2/v+r'^2v)/(2h)-u\cos\phi\), because \(|x-z|^2=r^2+r'^2-2rr'\cos\phi\). With \(v=(r/r')e^t\),
\[
\int_0^h\frac{p_s(x,y)p_{h-s}(y,z)}{p_h(x,z)}\,ds
=\frac{e^{-u\cos\phi}}{2\pi}\int_{\mathbb R}e^{-u\cosh t}\,dt
=\frac{e^{-u\cos\phi}K_0(u)}{\pi}.
\]
Integrating \eqref{eq:identity} in \(y\) and using \(\int p_s(x,y)p_{h-s}(y,z)\,dy=p_h(x,z)\) gives \eqref{eq:mass}.
\end{proof}

\begin{remark}
The integrand in \eqref{eq:identity} is the density of the bridge at time \(s\), so \(2\pi c_{h,x,z}(y)\) is the expected occupation density of the bridge at \(y\). For the free motion, Werner's first-moment computation identifies the limit of \(n^2\PP(\theta^y_t\in[2\pi n,2\pi(n+1)))\) as \((2\pi)^{-1}\int_0^tp_s(0,y)\,ds\) \cite[\S2]{werner}. Proposition~\ref{prop:occupation} is an exact, non-asymptotic version of this fact for bridges with arbitrary endpoints. Exactness is what allows subdivision: \eqref{eq:mass} does not depend on the endpoints, so the total coefficient of any subdivision of a path into bridges equals its duration divided by \(2\pi\).
\end{remark}

For the error terms we also need the mass of the coefficients on small sets and against logarithmic weights. By \eqref{eq:exp-bound} and \(\log_+(ab)\le\log_+a+\log_+b\),
\begin{equation}\label{eq:coef-pointwise}
c_{h,x,z}(y)\le C\Bigl(1+\log_+\frac{\sqrt h}{|y-x|}+\log_+\frac{\sqrt h}{|y-z|}\Bigr).
\end{equation}

\begin{lemma}\label{lem:small-sets}
\textup{(a)} If a measurable set \(E\) has area \(\alpha\), and \(T\) bridges of common duration \(h\) have coefficients \(c_1,\dots,c_T\), then
\begin{equation}\label{eq:small-sets}
\int_E\sum_{i=1}^Tc_i(y)\,dy\le CT\alpha\Bigl(1+\log_+\frac{\pi h}{\alpha}\Bigr).
\end{equation}
\textup{(b)} For all \(h,x,z\), \(\int c_{h,x,z}(y)(1+\log_+^2(1/u))\,dy\le Ch\).
\end{lemma}

\begin{proof}
(a) By layer-cake integration, for any point \(v\) and \(a>0\),
\[
\int_E\log_+\frac a{|y-v|}\,dy\le\int_0^\infty\min(\alpha,\pi a^2e^{-2s})\,ds\le\frac\alpha2\Bigl(1+\log_+\frac{\pi a^2}\alpha\Bigr).
\]
Apply this with \(a=\sqrt h\) to the two logarithms in \eqref{eq:coef-pointwise} and sum over \(i\).

(b) The parameters \(u,\phi\) are invariant under \((x,z,y)\mapsto(x,z,y)/\sqrt h\). Hence \(c_{h,x,z}(y)=c_{1,x/\sqrt h,z/\sqrt h}(y/\sqrt h)\), and it suffices to take \(h=1\). Where \(u\ge1\) the weight equals one, and \(\int c=1/(2\pi)\). If \(u<1\) then \(y\in B(x,1)\cup B(z,1)\), and there
\[
c\,\bigl(1+\log_+^2(1/u)\bigr)\le C\bigl(1+\log_+(1/r)+\log_+(1/r')\bigr)^3 .
\]
The integral of the latter over \(B(x,1)\cup B(z,1)\) is bounded by a constant independent of \(x,z\).
\end{proof}

\begin{proof}[Proof of Proposition~\ref{prop:mean}]
Condition on \(W_1=z\), which is almost surely nonzero. Given \(z\), the motion is a bridge of duration one from \(0\) to \(z\). Write \(c=c_{1,0,z}\), and let \(N_y\), \(\phi\) refer to this bridge.

For the sector \(S_n^\theta\), the increment condition \(2\pi n\le\phi+2\pi N_y<2\pi(n+1)\) selects \(N_y=n\) when \(\phi\ge0\), and \(N_y=n+1\) when \(\phi<0\). In both cases the selected index \(k\) satisfies \(k+\phi/2\pi=n+\psi\), where
\[
\psi(y)=\frac{\phi}{2\pi}\ \ (\phi\ge0),\qquad\psi(y)=1+\frac{\phi}{2\pi}\ \ (\phi<0),\qquad\psi\in[0,1).
\]
For \(|n|\ge3\) both selected indices have absolute value at least two, so \eqref{eq:exp-fine} and Lemma~\ref{lem:small-sets}(b) give
\[
\PP(y\in S_n^\theta\mid W_1=z)=\frac{c(y)}{(n+\psi(y))^2}+R(y),\qquad\int|R|\,dy\le\frac C{n^4}.
\]
Since \(|n+\psi|\ge\frac23|n|\), Taylor's formula gives \(|(n+\psi)^{-2}-n^{-2}+2\psi n^{-3}|\le Cn^{-4}\). Let \(y^*\) be the reflection of \(y\) in the line through \(0\) and \(z\). It preserves \(r,r'\) and changes \(\phi\) into \(-\phi\). Hence \(c(y^*)=c(y)\), and \(\psi(y)+\psi(y^*)=1\) off that line. Therefore \(\int c\psi=\frac12\int c=\frac1{4\pi}\) by \eqref{eq:mass}, and
\[
\EE\bigl[\Leb(S_n^\theta)\mid W_1=z\bigr]=\frac1{2\pi n^2}-\frac{2}{n^3}\cdot\frac1{4\pi}+O(n^{-4})=\frac1{2\pi n^2}\Bigl(1-\frac1n\Bigr)+O(n^{-4}),
\]
uniformly in \(z\). Integrating over \(z\) proves the first formula in \eqref{eq:mean}.

For \(S_n\) the selected index is \(n\), and \(k+\phi/2\pi=n+\phi/2\pi\) with \(|\phi/2\pi|<\frac12\). The same expansion applies, and now \(\int c\phi=0\) by the same reflection. This gives the second formula. The lower bound follows from \(\|X\|_p\ge|\EE X|\) for \(p\ge1\).
\end{proof}

\section{A local estimate for sums of independent indices}\label{sec:local}

By Lemma~\ref{lem:onebridge}, the closed indices of the short bridges have point probabilities asymptotic to \(c_i/k^2\). The local subexponential theory \cite{afk,fkz} describes the asymptotics of the probability that a sum of such variables takes a large value. We need a quantitative form of this at a single atom, uniform over the laws and with explicit dependence on the number of summands.

\begin{lemma}[One big jump at a single atom]\label{lem:local}
Let \(X_1,\dots,X_m\) be independent integer-valued random variables with laws \(p_i\). Suppose that, for \(|k|\ge2\),
\[
p_i(k)\le\frac{C_0c_i}{k^2},\qquad
\Bigl|p_i(k)-\frac{c_i}{k^2}\Bigr|\le\frac{C_0c_i}{k^2}\Bigl(\frac1{|k|}+\frac{L^2}{k^2}\Bigr),
\]
where \(L\ge1\) and \(0\le c_i\le C_0L\). Put \(C_*=\sum_ic_i\). Then, for every integer \(v\) with \(|v|\ge\max(8m,8)\),
\begin{equation}\label{eq:local}
\Bigl|\PP\Bigl(\sum_iX_i=v\Bigr)-\frac{C_*}{v^2}\Bigr|
\le\frac{CC_*}{v^2}\Bigl\{\frac{1+m+C_*\log|v|+m^3C_*}{|v|}+\frac{L^2}{v^2}\Bigr\},
\end{equation}
with \(C\) depending only on \(C_0\). The masses of the \(X_i\) at \(0,\pm1\) are arbitrary.
\end{lemma}

\begin{proof}
By symmetry we may take \(v>0\). For \(m=0\) both sides vanish. The main contribution comes from configurations in which the other variables have total absolute value at most \(v/4\), so that a single variable carries most of the sum; we show that all remaining configurations are of lower order. Put \(H=v/4\), \(S_i=\sum_{j\ne i}X_j\), and
\[
F_i=\Bigl\{\sum_{j\ne i}|X_j|\le H\Bigr\}.
\]
On \(\{\sum_jX_j=v\}\) the events \(F_i\) are disjoint, since \(F_i\) forces \(|X_i|\ge v-H>H\).

\emph{Contribution of the events \(F_i\).} Conditioning on the other variables, the contribution of \(F_i\) is \(\EE[\mathbf 1_{F_i}p_i(v-S_i)]\). For \(|S_i|\le H\), the hypotheses and differentiation of \(w\mapsto w^{-2}\) give
\[
\Bigl|p_i(v-S_i)-\frac{c_i}{v^2}\Bigr|\le\frac{Cc_i}{v^2}\Bigl(\frac{|S_i|+1}v+\frac{L^2}{v^2}\Bigr).
\]
The tail bound gives \(\EE[|X_j|\mathbf 1_{\{|X_j|\le H\}}]\le1+Cc_j\log(H+2)\). Since \(F_i\) forces \(|X_j|\le H\) for all \(j\ne i\),
\[
\EE[|S_i|\mathbf 1_{F_i}]\le m+CC_*\log v .
\]
Also \(\PP(|X_j|>a)\le Cc_j/a\) for \(a\ge2\), so \(\PP(F_i^c)\le CmC_*/H\). Summing over \(i\), the events \(F_i\) contribute \(C_*/v^2\) up to an error bounded by the right side of \eqref{eq:local}.

\emph{The remaining part.} On the part of \(\{\sum_jX_j=v\}\) not covered by any \(F_i\), some \(i\) has \(|X_i|\ge v/m\), because \(\sum_j|X_j|\ge v\). For this \(i\), some \(j\ne i\) has \(|X_j|>H/m\), because \(F_i\) fails. Condition on all variables other than \(X_i\). The required value of \(X_i\) is then determined and has absolute value at least \(v/m\ge8\), so its probability is at most \(Cm^2c_i/v^2\). By independence, the pair \((i,j)\) contributes at most
\[
\frac{Cm^2c_i}{v^2}\PP\bigl(|X_j|>H/m\bigr)\le\frac{Cm^3c_ic_j}{v^2H}.
\]
Summing over pairs gives \(Cm^3C_*^2/v^3\), which proves \eqref{eq:local}.
\end{proof}

\begin{remark}[The exact-sum restriction is needed]
The pair estimate used that the sum equals \(v\) exactly. Without this restriction, a single atom cannot be reached. Take \(m\ge8\) independent variables with atoms \(1/(mk^2)\) at \(\pm k\), \(k\ge1\), and the remaining mass \(p_0=1-\pi^2/(3m)\) at zero. Put \(t=v/4\). The event that exactly two coordinates lie in \((t/2,t)\) and all others vanish has probability
\[
\binom m2\Bigl(\sum_{t/2<k<t}\frac1{mk^2}\Bigr)^2p_0^{m-2}\asymp t^{-2},
\]
uniformly in \(m\), as \(t\to\infty\). On this event the sum of absolute values exceeds \(v/4\) while every coordinate is smaller than \(v/4\). Such cumulative events cannot give the \(O(v^{-3})\) error needed for a single atom.
\end{remark}

In our application the number of summands and the parameter \(L\) grow at most polylogarithmically in \(n\), and the target value is close to \(\pm n\). In this regime Lemma~\ref{lem:local} takes the following form.

\begin{corollary}\label{cor:local}
Assume in addition \(m\le C(\log n)^3\), \(L\le C\log n\) and \(|v\mp n|\le C(\log n)^2+1\). Then \(C_*\le C(\log n)^4\) and
\begin{equation}\label{eq:local-n}
\PP\Bigl(\sum_iX_i=v\Bigr)=\frac{C_*}{n^2}\Bigl(1+O\Bigl(\frac{(\log n)^{13}}n\Bigr)\Bigr),
\end{equation}
meaning an absolute error at most a constant times \(C_*b_n/n^2\), also when \(C_*=0\).
\end{corollary}

\begin{proof}
The term \(m^3C_*\) is \(O((\log n)^{13})\), and \(v^{-2}=n^{-2}(1+O((\log n)^2/n))\).
\end{proof}

\section{Fine-mesh geometry, uniformly in the spatial point}\label{sec:mesh}

We now cut the path into short bridges. Given the vertices of the mesh, three geometric quantities must be controlled uniformly in the spatial point \(y\): the number of short bridges that can contribute to the winding around \(y\), the winding of the polygon through the vertices, and the area of a thin tube around this polygon, where the bridge estimates degenerate.

Fix a failure exponent \(\beta>0\). For \(n\ge3\) choose
\begin{equation}\label{eq:mesh}
T=2\lceil n^{10}/2\rceil,\quad h=T^{-1},\quad R=\sqrt{\kappa\log n},\quad\rho=R\sqrt h,\quad\epsilon=n^{-40},
\end{equation}
with \(\kappa\) large, depending on \(\beta\). The mesh \(h\asymp n^{-10}\) is so fine that the tube around the polygon has negligible area, and the radius \(R\sqrt h\) of the disks below makes exits of the short bridges polynomially rare; \(T\) is even so that the loop can be split at time \(1/2\). Let \(z_i=W_{ih}\), \(0\le i\le T\), and let \(\Gamma\) be the polygon through these vertices, closed by the segment from \(z_T\) to \(0\). This segment is degenerate for the loop. Let \(\cT\) be the closed \(\epsilon\)-neighbourhood of \(\Gamma\), let \(n_\Gamma(y)\) be the index of \(\Gamma\) around \(y\notin\cT\), and let \(D_i=B(z_i,\rho)\), \(0\le i<T\).

\begin{lemma}\label{lem:mesh}
There is an event \(G_n\), measurable with respect to the vertices, with \(\PP(G_n^c)\le C_\beta n^{-\beta}\), on which
\begin{equation}\label{eq:good}
\begin{split}
&\max_i|z_i|\le R,\qquad\max_i|z_{i+1}-z_i|\le\rho/2,\qquad
\sup_y\#\{i:y\in D_i\}\le C_\beta(\log n)^3,\\
&\sup_{y\notin\cT}|n_\Gamma(y)|\le C_\beta(\log n)^2,\\
&\alpha:=\Leb(\cT)\le2\epsilon\bigl(R\sqrt T/2+R\bigr)+\pi(T+1)\epsilon^2=O_\beta\bigl(n^{-35}\sqrt{\log n}\bigr).
\end{split}
\end{equation}
\end{lemma}

\begin{proof}
\emph{A potential bound.} Let \(S_j\) be the planar Gaussian random walk with standard increments, let \(0\le f\le1\), and suppose \(\sup_x\EE_x\sum_{j<T}f(S_j)\le U\). Ordering the time indices in the \(k\)-th power of the sum and applying the Markov property gives Kac's moment bound \(\EE_x(\sum_{j<T}f(S_j))^k\le k!\,U^k\) \cite{fitzpitman}. Repeated indices are covered by including time zero in the potential. Hence \(\EE_xe^{\sum_jf(S_j)/(2U)}\le2\), and
\begin{equation}\label{eq:kac}
\PP_x\Bigl(\sum_{j<T}f(S_j)>2Ua\Bigr)\le2e^{-a}.
\end{equation}
The Gaussian density bound gives \(\PP_x(|S_j-y|\le b)\le\min(1,b^2/(2j))\) for \(j\ge1\), uniformly in \(x\) and \(y\). So the potential of a disk of radius \(b\ge1\) is at most \(Cb^2\log(T+2)\). For \(f_0(x)=\min(1,|x|^{-2})\), layer-cake integration gives \(\EE_xf_0(S_j-y)\le\int_0^1\min(1,(2js)^{-1})\,ds=(1+\log(2j))/(2j)\), so the potential of \(f_0(\cdot-y)\) is at most \(C\log^2(T+2)\).

\emph{Range and increments.} Gaussian tails give
\[
\PP(\max_i|z_{i+1}-z_i|>\rho/2)\le Te^{-R^2/8},
\qquad
\PP(\sup_{s\le1}|W_s|>R)\le Ce^{-R^2/C}.
\] For \(\kappa\) large these are \(O(n^{-\beta})\). When both bounds hold, the polygon has length at most \(T\rho/2+R=R\sqrt T/2+R\). A segment of length \(l\) has an \(\epsilon\)-neighbourhood of area at most \(2\epsilon l+\pi\epsilon^2\), which gives the bound on \(\alpha\).

\emph{Overlap.} Use a deterministic translated square lattice of mesh \(\epsilon/4\) in \([-2n,2n]^2\) that avoids the origin. It has \(O(n^{82})\) points. If all vertices lie in \(B(0,n/2)\), every point of every \(D_i\) lies in \([-n,n]^2\). Every point of \([-n,n]^2\) lies within \(\epsilon/2\) of a lattice point \(y'\), and \(y\in D_i\) implies \(|z_i-y'|\le2\rho\). Apply \eqref{eq:kac} to the rescaled walk \(z_i/\sqrt h\) and the disk of radius \(2R\) around \(y'/\sqrt h\), with potential \(O(R^2\log T)\) and \(a\) a large multiple of \(\log n\). A union bound over the lattice bounds the overlap by \(O(R^2\log^2n)=O(\log^3n)\), with failure probability \(O(n^{-\beta})\).

\emph{Polygon winding.} Fix \(y\ne0\) and let \(\xi_i(y)=\operatorname{Arg}((z_{i+1}-y)/(z_i-y))\in(-\pi,\pi]\). For the motion these are martingale differences: reflecting the Gaussian increment in the line through \(z_i\) and \(y\) changes the sign of \(\xi_i\). Moreover \(|\xi_i|\le\pi\) and
\begin{equation}\label{eq:angle-var}
\EE\bigl(\xi_i(y)^2\mid\mathcal F_{ih}\bigr)\le C\min\Bigl(1,\frac h{|z_i-y|^2}\Bigr).
\end{equation}
Indeed, on increments of size at most \(|z_i-y|/2\) the angle is at most twice the increment divided by \(|z_i-y|\), and larger increments have probability at most \(e^{-|z_i-y|^2/(8h)}\). The predictable quadratic variation \(V_T(y)\) is therefore bounded by \(C\) times the \(f_0\)-functional of the rescaled walk. By \eqref{eq:kac}, \(V_T(y)\le C\log^3n\) outside an event of probability \(O(n^{-\beta-82})\). For \(|\lambda|\pi\le1\), the inequality \(e^w\le1+w+w^2\) on \(|w|\le1\) shows that \(\exp(\lambda\sum_{i<k}\xi_i-\lambda^2V_k)\) is a supermartingale. Hence, if \(x/(2v)\le1/\pi\),
\[
\PP\Bigl(\Bigl|\sum_{i<T}\xi_i\Bigr|\ge x,\ V_T\le v\Bigr)\le2e^{-x^2/(4v)},
\]
which is Freedman's inequality \cite{freedman}. With \(v=C\log^3n\) and \(x=C'\log^2n\) for \(C'\) large, the failure probability is \(O(n^{-\beta-82})\). Take a union bound over the lattice. Almost surely no lattice point lies on \(\Gamma\): given the initial point of a segment, the endpoints for which the segment passes through a fixed point form a null set. The closing segment adds at most \(\pi\) to the angle. If \(y\in[-n,n]^2\setminus\cT\), the segment from \(y\) to a lattice point within \(\epsilon/2\) does not meet \(\Gamma\), so the index is the same at both points. Outside \([-n,n]^2\) the index vanishes when all vertices lie in \(B(0,n/2)\). This proves the bound on \(n_\Gamma\).

\emph{The loop.} The restriction of the loop to \([0,1/2]\) has density \(p_{1/2}(W_{1/2},0)/p_1(0,0)=2e^{-|W_{1/2}|^2}\le2\) with respect to Brownian motion, and the time-reversed second half has the same bound. Apply the estimates above to the two halves, with \(T/2\) steps each, and take a union bound. Independence of the halves is not needed. The polygon angle is the angle of the first half minus that of the reversed second half. The left endpoints of the second half and of its reversal differ only by exchanging the two end vertices, so the disk counts differ by at most one. The null-set argument applies under the absolutely continuous half-path laws, and the range and increment bounds transfer in the same way.
\end{proof}

\section{Conditional confinement and the conditional mean}\label{sec:mean}

In this section the vertices are fixed, and we compute the conditional mean of the sector area. Given the vertices, the winding around \(y\) splits into independent contributions of the short bridges, to which Corollary~\ref{cor:local} applies.

Condition on the vertices, on \(G_n\). For both the motion and the loop the \(T\) short bridges between successive vertices are then independent, because the Brownian transition densities factor over the mesh intervals. Replace each short bridge by its conditional law given that it stays in \(D_i\). Each coordinate is conditioned separately, so the confined bridges are still independent.

Each original bridge is its linear interpolation plus a Brownian bridge of duration \(h\). By \eqref{eq:good} the interpolation stays within \(\rho/2\) of \(z_i\). The representation \(B_s-(s/h)B_h\) and the reflection principle therefore give
\begin{equation}\label{eq:exit}
\eta_i:=\PP\bigl(\text{bridge }i\text{ leaves }D_i\mid(z_j)\bigr)\le Ce^{-R^2/C}=:\eta .
\end{equation}
A law and its conditioning on an event of probability \(1-\eta_i\) are at total-variation distance \(\eta_i\). So the original and confined conditional product laws are at distance at most \(T\eta\). We use this to compare probabilities, not unbounded moments.

\emph{The target index.} For \(y\notin\cT\), every vertex is at distance at least \(\epsilon\) from \(y\). Hence \(u_i=|z_i-y||z_{i+1}-y|/h\ge\epsilon^2/h\) and \(\log_+(1/u_i)\le C\log n\). Under confinement, only the \emph{active} bridges, those with \(y\in D_i\), can have a nonzero closed index, because each closed bridge then lies in the convex disk \(D_i\). Their number \(m(y)\) is at most \(C(\log n)^3\). Since the path closed by the segment from \(z_T\) to \(0\) is homologous to \(\Gamma\) plus the short bridges closed by their chords, its index is
\begin{equation}\label{eq:decomp}
n_W(y)=n_\Gamma(y)+\sum_{i:\,y\in D_i}N_i(y).
\end{equation}
Each sector is described by a target value \(\tau_n(y)\) of \(n_W(y)\), which depends only on \(y\) and the endpoints. For \(S_n\) and the loop, \(\tau_n=n\). For \(S_n^\theta\), let \(\phi_0(y)\in(-\pi,\pi)\) be the angle of the chord from \(0\) to \(z_T\) seen from \(y\). Then the full increment is \(\phi_0+2\pi n_W\), so \(\tau_n=n\) if \(\phi_0\ge0\) and \(\tau_n=n+1\) otherwise. For Werner's sectors \(\tau_n\in\{n-1,n,n+1\}\) (Remark~\ref{rem:werner-convention}). In every case the target \(v(y)=\tau_n(y)-n_\Gamma(y)\) for the sum in \eqref{eq:decomp} satisfies \(|v(y)-n|\le C(\log n)^2+1\) on \(G_n\).

\begin{proposition}[Conditional mean]\label{prop:condmean}
Let \(\cA_n^{\mathrm{conf}}\) be the area of the sector for the confined path. On \(G_n\),
\begin{equation}\label{eq:condmean}
\bigl|2\pi n^2\,\EE\bigl(\cA_n^{\mathrm{conf}}\mid(z_j)\bigr)-1\bigr|\le C_\beta b_n .
\end{equation}
The same holds for \(n\le-3\) with \(b_{|n|}\).
\end{proposition}

\begin{proof}
Write \(c_i(y)=c_{h,z_i,z_{i+1}}(y)\) and \(C_*(y)=\sum_{i:\,y\in D_i}c_i(y)\). Under the original short-bridge laws the active indices are independent and satisfy Lemma~\ref{lem:onebridge}, with \(L=O(\log n)\) off \(\cT\). Their confined joint law is within total variation \(m(y)\eta\). Corollary~\ref{cor:local} therefore gives, for \(y\notin\cT\),
\begin{equation}\label{eq:pointwise}
\Bigl|\PP\bigl(y\in S_n^{\mathrm{conf}}\mid(z_j)\bigr)-\frac{C_*(y)}{n^2}\Bigr|\le\frac{Cb_nC_*(y)}{n^2}+m(y)\eta .
\end{equation}
Outside \(\cT\) and the union of the disks, \eqref{eq:decomp} reduces to \(n_\Gamma(y)\), which is bounded by \(C(\log n)^2\), so the high sector is empty there. Since \(\int m(y)\,dy=\sum_i\Leb(D_i)=\pi R^2\) and \(\int\sum_ic_i=Th/(2\pi)=1/(2\pi)\), integrating \eqref{eq:pointwise} gives
\begin{equation}\label{eq:integrated}
\Bigl|2\pi n^2\EE\bigl(\cA_n^{\mathrm{conf}}\mid(z_j)\bigr)-2\pi\int_{\cT^c}C_*(y)\,dy\Bigr|\le C\bigl(b_n+n^2R^2\eta+n^2\alpha\bigr).
\end{equation}
By \eqref{eq:mass}, \(2\pi\int\sum_ic_i=1\), and two pieces of this mass are missing from \(2\pi\int_{\cT^c}C_*\). The mass outside the disks is small by \eqref{eq:identity}:
\begin{equation}\label{eq:outside}
\sum_i\int_{D_i^c}c_i(y)\,dy=\frac1{2\pi}\sum_i\int_0^h\PP_h^{z_i,z_{i+1}}(W_s\notin D_i)\,ds\le\frac{\eta}{2\pi}.
\end{equation}
The mass on \(\cT\) is bounded by \eqref{eq:small-sets}. From \eqref{eq:mesh}--\eqref{eq:good},
\begin{equation}\label{eq:tube}
n^2\alpha=O\bigl(n^{-33}\sqrt{\log n}\bigr),\qquad
T\alpha\Bigl(1+\log_+\frac{\pi h}\alpha\Bigr)=O\bigl(n^{-25}(\log n)^{3/2}\bigr).
\end{equation}
For the second bound, note that \(\alpha\mapsto\alpha(1+\log(\pi h/\alpha))\) is increasing for \(\alpha<\pi h\), so the upper bound on \(\alpha\) may be substituted. Choose \(\kappa\) so large that \(\eta\le Cn^{-\beta-20}\). Then \eqref{eq:integrated}--\eqref{eq:tube} give \eqref{eq:condmean}. For negative \(n\), use \eqref{eq:local-n} near \(-n\).
\end{proof}

\section{Concentration and proof of the main theorem}\label{sec:concentration}

It remains to show that the sector area is close to its conditional mean, and to return from the confined bridges to the original path.

Change one confined bridge, keeping its endpoints and all other bridges fixed. The old bridge followed by the reversed new bridge is a closed curve inside the convex disk \(D_i\), so it has index zero outside \(D_i\). Hence the index, and also the continuous angular increment, is unchanged outside \(D_i\), and the sector area changes by at most \(\Leb(D_i)=\pi R^2/T\). McDiarmid's bounded-differences inequality for independent coordinates \cite{mcd} gives
\begin{equation}\label{eq:mcd}
\PP\Bigl(\bigl|2\pi n^2\cA_n^{\mathrm{conf}}-2\pi n^2\EE(\cA_n^{\mathrm{conf}}\mid(z_j))\bigr|>a\ \Bigm|\ (z_j)\Bigr)\le2\exp\Bigl(-\frac{a^2T}{2\pi^4n^4R^4}\Bigr).
\end{equation}
The inequality applies to independent coordinates with values in path spaces: reveal the bridges one by one, and note that the increments of the resulting Doob martingale lie in intervals of length at most \(2\pi^2n^2R^2/T\).

We now combine the estimates. Let \(C_\beta\) be the constant in \eqref{eq:condmean}. On \(G_n\), the event \(|2\pi n^2\cA_n^{\mathrm{conf}}-1|>(C_\beta+1)b_n\) forces a deviation larger than \(b_n\) from the conditional mean. Hence \eqref{eq:mcd} with \(a=b_n\) and the total-variation bound \(T\eta\) give, on \(G_n\),
\[
\PP\bigl(|2\pi n^2\cA_n-1|>(C_\beta+1)b_n\bigm|(z_j)\bigr)\le2\exp\Bigl(-\frac{b_n^2T}{2\pi^4n^4R^4}\Bigr)+T\eta .
\]
Since \(T\asymp n^{10}\) and \(R^2=\kappa\log n\), the exponent is of order \(n^4(\log n)^{24}\), and \(T\eta\le Cn^{-\beta-10}\). Adding \(\PP(G_n^c)\le C_\beta n^{-\beta}\), we find that for every \(\beta>0\) there is \(C'_\beta\) with
\begin{equation}\label{eq:tail}
\PP\bigl(|2\pi n^2\cA_n-1|>C'_\beta b_n\bigr)\le C'_\beta n^{-\beta}+2\exp\bigl(-n^4(\log n)^{24}/C'_\beta\bigr).
\end{equation}
This bound concerns the original path. The auxiliary mesh and the confinement depend on \(n\) and \(\beta\), but the random variable in \eqref{eq:tail} does not, so no coupling across different values of \(n\) is needed. The same bound holds for negative \(n\).

\begin{proof}[Proof of Theorem~\ref{thm:main}]
Take \(\beta>1\) in \eqref{eq:tail}. The first Borel--Cantelli lemma gives the almost sure statement of Theorem~\ref{thm:main}, for both signs of \(n\).

For moments, let \(W^*=\sup_{s\le1}|W_s|\). It has a Gaussian tail, by the reflection principle for the motion and by the half-path comparison of Lemma~\ref{lem:mesh} for the loop. If \(|y|>W^*\), the path stays in a half-plane avoiding \(y\), so its angular increment around \(y\) is smaller than \(\pi\) in absolute value and its closed index is zero. Hence, for \(|n|\ge2\) and every sector considered,
\begin{equation}\label{eq:crude}
0\le\cA_n\le\pi(W^*)^2,\qquad\bigl\|2\pi n^2\cA_n-1\bigr\|_{2p}\le C_pn^2 .
\end{equation}
Let \(X=2\pi n^2\cA_n-1\) and \(p\ge1\). Split \(\EE|X|^p\) on the event in \eqref{eq:tail} and use the Cauchy--Schwarz inequality on it:
\[
\EE|X|^p\le(C'_\beta b_n)^p+\bigl(\EE|X|^{2p}\bigr)^{1/2}\PP\bigl(|X|>C'_\beta b_n\bigr)^{1/2}\le(C'_\beta b_n)^p+C_{p,\beta}n^{2p-\beta/2}.
\]
With \(\beta>6p\) the last term is \(O(n^{-p})=O(b_n^p)\). This proves \eqref{eq:main} for \(p\ge1\), and the case \(0<p<1\) follows from \(\|X\|_p\le\|X\|_1\).
\end{proof}

In particular, for every \(\gamma<1\), \(|n|^\gamma\,|2\pi n^2\cA_n-1|\to0\) almost surely.

\begin{proof}[Proof of Corollary~\ref{cor:loop}]
By \eqref{eq:main}, \(2\pi n^2A_n\to1\) in every \(L^p\). For \(p\ge1\) the norms converge, so \(\EE[(2\pi n^2A_n)^p]\to1\). For \(0<p<1\) use \(|a^p-b^p|\le|a-b|^p\) for \(a,b\ge0\). For the loop, \(\EE A_n=(2\pi n^2)^{-1}\) exactly \cite[Theorem~5.1]{gt}, so
\[
n^4\EE[A_n^2]-\frac1{4\pi^2}=\EE\Bigl(n^2A_n-\frac1{2\pi}\Bigr)^2=O\bigl(b_{|n|}^2\bigr),
\]
which is \eqref{eq:loop2}.
\end{proof}

\begin{proof}[Proof of Corollary~\ref{cor:cumulative}]
Write \(D_N=\sum_{k\ge N}\Leb(S_k)\), and use \(\bigl|N\sum_{k\ge N}k^{-2}-1\bigr|\le2/N\). For \(p\ge1\), Minkowski's inequality and \eqref{eq:main} give
\[
\bigl\|2\pi ND_N-1\bigr\|_p\le\frac2N+N\sum_{k\ge N}\frac{\|2\pi k^2\Leb(S_k)-1\|_p}{k^2}\le\frac2N+C_pN\sum_{k\ge N}\frac{(\log k)^{13}}{k^3}\le C_p\frac{(\log N)^{13}}N .
\]
The case \(p<1\) follows from \(\|X\|_p\le\|X\|_1\). Almost surely \(|2\pi k^2\Leb(S_k)-1|\le C_\omega b_k\) for all \(k\ge3\), and the same summation gives the almost sure bound. For the mean, \(\EE[2\pi k^2\Leb(S_k)]=1+O(k^{-2})\), by \eqref{eq:mean} for the motion and by \cite[Theorem~5.1]{gt} for the loop. Since \(\sum_{k\ge N}k^{-2}=N^{-1}+\frac12N^{-2}+O(N^{-3})\), we get \(\EE[2\pi ND_N]=1+\frac1{2N}+O(N^{-2})\). Hence \(\|2\pi ND_N-1\|_1\ge\frac1{2N}-O(N^{-2})\), which gives the claimed lower bound in every \(L^p\) with \(p\ge1\).
\end{proof}

\section{The spatial distribution of a single sector}\label{sec:space}

The proof of Theorem~\ref{thm:main} used the occupation identity only after integration over the plane. Keeping a test function inside the integral gives the spatial statement, with the same three steps: conditional mean, concentration and Borel--Cantelli.

\begin{proof}[Proof of Theorem~\ref{thm:space}]
\emph{Conditional mean.} Fix a bounded Lipschitz function \(f\ne0\), with Lipschitz constant \(J\), and put \(Q=h\sum_{i<T}f(z_i)\). Multiply \eqref{eq:pointwise} by \(f\) and integrate. The errors are \(\|f\|_\infty\) times those in \eqref{eq:integrated}--\eqref{eq:tube}, and restoring the omitted coefficient mass costs \(\|f\|_\infty\) times the bounds in \eqref{eq:outside}--\eqref{eq:tube}. So the confined conditional mean of \(\mu_n(f)\) differs from \(2\pi\int f\sum_ic_i\) by \(O_\beta(\|f\|_\infty b_{|n|})\). By \eqref{eq:identity}, \(2\pi\int f\sum_ic_i\) is the original conditional mean of \(\nu_W(f)\). Before leaving its disk, each short bridge satisfies \(|f(W_s)-f(z_i)|\le J\rho\), and the exit probability is at most \(\eta\). So this conditional mean differs from \(Q\) by at most \(J\rho+2\|f\|_\infty\eta\) on \(G_n\).

\emph{Concentration.} Changing bridge \(i\) changes \(\mu_n(f)\) by at most \(2\pi n^2\|f\|_\infty\Leb(D_i)\), because the two sector indicators agree off \(D_i\). Apply \eqref{eq:mcd} with this oscillation, and transfer the bound to the original law at cost \(T\eta\). On the event of no exit, \(|\nu_W(f)-Q|\le J\rho\) also holds for the actual path, and \(\rho=O_\beta(n^{-5}\sqrt{\log n})\). This gives a bound of the form \eqref{eq:tail} for \(|\mu_n(f)-\nu_W(f)|\), with constants depending on \(f\) and \(\beta\). By \eqref{eq:crude}, \(|\mu_n(f)-\nu_W(f)|\le\|f\|_\infty(2\pi^2n^2(W^*)^2+1)\). The Borel--Cantelli and moment arguments of Section~\ref{sec:concentration} now apply verbatim.

\emph{Weak convergence.} Take a countable family of compactly supported Lipschitz functions that is uniformly dense in \(C_0(\mathbb R^2)\), and add the constant \(1\). Intersect the corresponding almost sure events, for both signs of \(n\). Convergence on the family extends to \(C_0(\mathbb R^2)\) because the total masses are bounded. The masses converge to \(\nu_W(1)=1\), so vague convergence is weak convergence. For duration \(t\), rescale space by \(\sqrt t\) and area and time by \(t\).
\end{proof}

\section{Concluding remarks and open questions}\label{sec:questions}

A single high winding sector carries two pieces of information about the path: its total area records the duration, and its spatial distribution records where that time was spent. The mechanism is the exact identity \eqref{eq:identity}: each bridge winds \(k\) times around \(y\) with probability equal to its expected occupation density at \(y\), divided by \(2\pi k^2\), up to lower-order terms. The rest of the argument controls how several bridges can share one winding level. We end with some questions that our methods leave open.

\begin{enumerate}
\item \emph{Fluctuations.} For the motion with the increment convention, Proposition~\ref{prop:mean} shows that the rate \(1/n\) is attained by the mean. For the loop and for the chord-closed sectors, the mean is \(1+O(n^{-2})\). What is the order of \(\operatorname{Var}(n^2\cA_n)\) in these cases, and is there a limit law for the centred and rescaled area?
\item \emph{Joint behaviour of levels.} The covariance of \(\cA_n\) and \(\cA_m\) enters the renormalization of the Amperean area \(\sum_kk^2\cA_k\) \cite{amp,renorm}. Our estimates treat each level separately.
\item \emph{Uniformity in time.} The function \(t\mapsto A_n^t\) is not monotone. Does \(2\pi n^2A_n^t\to t\) hold almost surely, uniformly for \(t\) in compact sets?
\item \emph{The logarithmic factor.} The exponent \(13\) comes from the uniform bound on the number of overlapping bridges, and was not optimized. Is the true almost sure order \(1/n\)?
\item \emph{Other paths.} Analogous single-level questions arise for planar random walks, for Brownian motion on surfaces, and for winding fields of loop soups \cite{lejan}.
\end{enumerate}

\clearpage
\section*{Statements and Declarations}
\noindent\textit{Data availability.} This work uses no empirical datasets.

\noindent\textit{Formalization.} For the accompanying formalization code, see the
\href{https://github.com/FrontierX-Lab/brownian-winding-formalization}{Brownian winding formalization repository}.

\begingroup\renewcommand{\addcontentsline}[3]{}\section*{Acknowledgements}\endgroup
We acknowledge GeWu SciLab for providing the collaborative research environment in which this project was developed.
We used Bohrium's Large Knowledge Model (LKM) to search the literature for earlier results on Werner's winding-sector questions.
Renqiu Xia is supported by the National Natural Science Foundation of China (Grant~No.~6260070460).

\section*{Disclosure of automated assistance}
Qwen4-Max and DeepSeek-V4.1-Flash in the GeWu research group completed a proof covering all three winding-sector results and cross-checked the key estimates. OpenAI GPT-6.2 Astra and Anthropic Claude Opus 5.5 contributed to the treatment of spatial convergence and convergence rates and to the revision of the manuscript.

\end{document}